\documentclass{article}
\usepackage{graphicx} 
\usepackage{latexsym,color,amsmath,amsthm,amssymb,amscd,amsfonts}
\usepackage{url}
\usepackage{scalefnt}
\usepackage[font=small,labelfont=bf]{caption}
\usepackage{float}
\usepackage{graphicx}
\usepackage{amsmath}
\usepackage{amsmath}
\usepackage{relsize}
\usepackage{mathrsfs}
\usepackage{upgreek}
\usepackage{sectsty}
\usepackage{bbm}
\usepackage{tikz}
 \usetikzlibrary{patterns}

\newtheoremstyle{nonum}{}{}{\itshape}{}{\bfseries}{.}{ }{\thmnote{#3}}

\newtheorem{thm}{Theorem}[section]
\newtheorem*{thm*}{Theorem}

\newtheorem{prop}[thm]{Proposition}
\newtheorem*{prop*}{Proposition}

\newtheorem{lem}[thm]{Lemma}
\newtheorem*{lem*}{Lemma}

\newtheorem*{rem*}{Remark}

\newtheorem*{conj*}{Conjecture}

\newtheorem*{definition*}{Definition}

\newtheorem*{fact*}{Fact}

\newtheorem*{rems*}{Remarks}

\newcommand{\R}{\mathbb R}

\def\eps{{\varepsilon}}

\def\conv{{\rm conv}}

\def\rank{{\rm rank}}

\title{Perturbed triangular matrices have high rank: proof and applications}
\author{Tomer Milo}
\date{}

\begin{document}

\maketitle

\begin{abstract}
A classical result of Alon gives a lower bound on the rank of a perturbed identity matrix. We establish an analogous result for perturbed triangular matrices. We present applications and discuss the tightness of our bound.
\end{abstract}

\section{Introduction}

The following result of Alon \cite{Alon2009} states that a perturbed identity matrix must have high rank.

\begin{thm}\label{thm:alon}
    Let $A = (a_{ij})_{i,j=1}^n$ be a real $n$ by $n$ matrix such that $|a_{i,i}| \geq \frac{1}{2}$ for all $i$ and $|a_{ij}| \leq \eps$ for all $i \neq j$, where $\frac{1}{2\sqrt{n}} \leq \eps < \frac{1}{4}$. Then,
    \[ \operatorname{rank}A \geq c \frac{\log n}{\eps^2 \log(\frac{1}{\eps})}, \]
    where $c>0$ is an absolute constant.
\end{thm}

\noindent Our main result is an analogue of the above theorem for a perturbed triangular matrix. We prove

\begin{thm}\label{thm: main}
    Let $C>0$ be some constant. Let $A = (a_{ij})_{i,j=1}^n$ be a real $n$ by $n$ matrix such that $|a_{ii}| \geq 1$ for all $i$, $|a_{ij}| \leq C$ for all $i>j$, and $|a_{ij}| \leq \eps$ for all $i<j$, where $0 < \eps < \frac{1}{2}$. Then,
    \[ 
 \operatorname{rank}A \geq
\begin{cases}
    c\frac{n}{\log(\frac{1}{\eps})}
    \log\left(1+\frac{\log(\frac{1}{\eps})}{n\eps^2}\right),
    & \eps \leq \sqrt{\frac{\log n}{n}} \\[8pt]
    c\frac{\log n}{\eps^2\log(\frac{1}{\eps})},
    & \eps > \sqrt{\frac{\log n}{n}},
\end{cases}
    \]
where $c>0$ depends only on $C$.
\end{thm}
\noindent This improves the bound $\operatorname{rank}A \geq c \min \{ \frac{n}{\log n}, \frac{1}{\eps^2 \log^2(\frac{1}{\eps})}\}$ obtained in Lemma 4.3 of \cite{IMOR2020}.
In this paper we present the proof of the theorem, describe several applications, and discuss the question of its tightness.

\textbf{Use of AI tools.} The proof of Theorem \ref{thm: main} was discovered using the ChatGPT Astra model, as well as the construction in Proposition \ref{prop:sharpness-critical-scale}. The applications presented in section 3 were obtained by the author. Specifically, the first application on approximating convex bodies with polytopes was the author's personal motivation behind the main Theorem, and that connection was made before the AI era, in the author's master's thesis. The second application is a variation on a very similar application of Theorem \ref{thm:alon} which appears as Proposition 5.1 in \cite{Alon2009}.
\\
The paper was written by the author, who used AI for corrections and revisions.

\section{Proof of Theorem \ref{thm: main}}
In this section we prove the main theorem of this paper.

\begin{proof}[Proof of Theorem \ref{thm: main}] By normalizing each row we may assume $|a_{ii}|=1$ for all $i$, and we also assume $C \geq 1$ (as otherwise we replace it by $\max\{C,1\}$).
    Let $r = \operatorname{rank}A$. We may write $A =  (a_{ij})_{i,j=1}^n = (\langle u_i,v_j \rangle)_{i,j=1}^n$ for some $u_i,v_j \in \R^r$. Fix $q>1$ and $\lambda >0$ to be chosen later. Let $S = \sum_{j=1}^n q^{-j} (v_j \otimes v_j)$. We define a sequence of matrices $V_i$ as follows: $V_0 = (1+\lambda)S$, $V_n = \lambda S$, and 
    \[ V_i = \lambda S + \sum_{j=i+1}^n q^{-j} (v_j \otimes v_j), \]
so that $V_{i-1} = V_i + q^{-i}(v_i \otimes v_i)$.
We use the formula $\det(M + x \otimes y) = \det(M)(1+\langle M^{-1}x,y \rangle)$ which holds for any invertible matrix $M$ and get
\[ \det(V_{i-1}) = \det(V_i)(1 + q^{-i}\langle v_i, V_i^{-1} v_i \rangle),  \]
which gives
\begin{equation}\label{eq:det ratio} \prod_{j=1}^n (1+q^{-j}\langle v_j, V_j^{-1} v_j \rangle) \leq \frac{\det(V_0)}{\det(V_n)} = \left(\frac{1+\lambda}{\lambda}\right)^r \end{equation}
We bound the left hand side of (\ref{eq:det ratio}) from below as follows. For each $i$, we have
\[
\begin{aligned}
    \langle u_i,V_i u_i\rangle
    &= \langle u_i,(\lambda S+
    \sum_{j=i+1}^{n}q^{-j}(v_j\otimes v_j))u_i \rangle
    = \lambda\sum_{j=1}^{n}q^{-j}a_{ij}^{2}
    +\sum_{j=i+1}^{n}q^{-j}a_{ij}^{2} \\[4pt]
    &\leq \lambda C^2\sum_{j=1}^{n}q^{-j}
    +\eps^{2}\sum_{j=i+1}^{n}q^{-j}.
\end{aligned}
\]
Choosing $\lambda = \frac{\eps^2}{C^2 q^n - \eps^2}$ and summing a geometric series, we get
\begin{equation}\label{eq:u_i and V_i} \langle u_i, V_i u_i \rangle \leq q^{-i} \frac{\eps^2}{q-1} .\end{equation}

Since $V_i$ is positive definite, its symmetric square root $V_i^{1/2}$ and inverse square root $V_i^{-1/2}$ exist. Using $1 = |\langle v_i, u_i \rangle|$ and Cauchy-Schwarz gives
\[ 1 = |\langle u_i,v_i \rangle|^2 = |\langle V_i^{1/2} V_i^{-1/2} u_i, v_i \rangle|^2 = |\langle V_i^{1/2} u_i, V_i^{-1/2}v_i \rangle|^2 \leq \langle u_i, V_i u_i \rangle \langle v_i, V_i^{-1} v_i \rangle  \]
Combining this with (\ref{eq:u_i and V_i}), we get
\[ \langle v_i, V_i^{-1}v_i \rangle \geq q^i \frac{q-1}{\eps^2}. \]
Plugging this last estimate into the left hand side of (\ref{eq:det ratio}) and using the definition of $\lambda$ gives
\[ \left(1+\frac{q-1}{\eps^2}\right)^n \leq \left(\frac{1+\lambda}{\lambda}\right)^r = \left(\frac{C^2q^n}{\eps^2}\right)^r .\]
Choosing $q = 1 + \eps^2s$ and taking logs
\begin{equation}\label{eq:r general bound with s} r \geq \frac{n\log(1+s)}{n\eps^2s + 2\log(\frac{C}{\eps})}, \end{equation}
and this holds for all $0<\eps < 1$ and $C \geq 1$.
Finally, choosing  $s = \frac{2\log(\frac{C}{\eps})}{n\eps^2}$ (and using $\eps < \frac{1}{2}$) gives
\[ r \geq c \frac{n}{\log(\frac{1}{\eps})}\log\left(1+ \frac{\log(\frac{1}{\eps})}{n\eps^2}\right), \]
where $c>0$ depends only on $C$. To get the second bound for $\eps > \sqrt{\frac{\log n}{n}}$, we take Hadamard products of $A$, as was done in \cite{Alon2009}. Writing $A^{\circ k}$ for the $k$-fold Hadamard product of $A$ with itself, $A^{\circ k}$ is a matrix with lower entries bounded above in magnitude by $C^k$, diagonal entries bounded below in magnitude by $1$, and upper entries bounded above in magnitude by $\eps^k$. Applying \eqref{eq:r general bound with s} to $A^{\circ k}$,
with $C$ replaced by $C^k$, $\eps$ replaced by $\eps^k$, and
\[
s=\frac{2k\log(C/\eps)}{n\eps^{2k}},
\]
gives
\[
\binom{r+k-1}{k}
\ge \operatorname{rank}(A^{\circ k})
\ge
\frac{n}{4k\log(C/\eps)}
\log\left(1+\frac{2k\log(C/\eps)}{n\eps^{2k}}\right).
\]
Since $C\ge1$ and $\eps<1/2$,
\[
\log(1/\eps)\le\log(C/\eps)
\le\left(1+\frac{\log C}{\log2}\right)\log(1/\eps).
\]
Consequently,
\[
\binom{r+k-1}{k}
\ge c_0\frac{n}{k\log(1/\eps)}
\log\left(1+\frac{k\log(1/\eps)}{n\eps^{2k}}\right),
\]
where
\[
c_0=\frac{1}{4(1+\log C/\log2)}>0
\]
depends only on $C$, independently of $k$.
Choose $k=\left\lfloor
\frac{\log n-\log\log n}{2\log(\frac{1}{\eps})}
\right\rfloor.$ Our assumption $\eps>\sqrt{\log n/n}$ ensures that $k\ge1$.
Moreover,
\[
2k\log(\frac{1}{\eps})\le\log n-\log\log n,
\qquad\text{so}\qquad
n\eps^{2k}\ge\log n.
\]
Consequently,
\[
0<\frac{k\log(\frac{1}{\eps})}{n\eps^{2k}}\le\frac12.
\]
Using $\log(1+x)\ge x/2$ for $0\le x\le1$, we obtain
\[
\binom{r+k-1}{k}
\ge
c_0\frac{n}{k\log(\frac{1}{\eps})}
\frac{k\log(\frac{1}{\eps})}{2n\eps^{2k}}
=\frac{c_0}{2}\eps^{-2k}.
\]
Set $b=\min\{c/2,1\}$. Thus
\begin{equation}\label{eq:binomial-power-lower-bound}
\binom{r+k-1}{k}\ge b\eps^{-2k}.
\end{equation}
Choose an integer $K\ge1$, depending only on $b$, such that
$b^{1/K}\ge3/4$. If $k\ge K$, the bound
$\binom{r+k-1}{k}
\le\left(\frac{e(r+k-1)}{k}\right)^k$
and \eqref{eq:binomial-power-lower-bound} imply
\[
\frac{e(r+k-1)}{k}
\ge b^{1/k}\varepsilon^{-2}
\ge\frac{3}{4\varepsilon^2}.
\]
Therefore,
\[
r \ge 1+k\left(\frac{3}{4e\eps^2}-1\right) =1+\frac{k}{\eps^2}
\left(\frac{3}{4e}-\eps^2\right) \ge \frac{3-e}{4e}\frac{k}{\eps^2},
\]
where the last inequality uses $\eps^2\le1/4$.
If $1\le k<K$, use instead
$\binom{r+k-1}{k}\le r^k$.
Equation \eqref{eq:binomial-power-lower-bound} gives
\[
r\ge b^{1/k}\eps^{-2}
\ge b\eps^{-2}
\ge\frac{b}{K}\frac{k}{\eps^2}.
\]
Thus, in both cases,
\[
r\ge c_1\frac{k}{\varepsilon^2},
\qquad
c_1=\min\left\{\frac{3-e}{4e},\frac{b}{K}\right\}>0,
\]
where $c_1$ depends only on $C$.
Finally, since the quantity inside the floor defining $k$ is greater
than $1$,
\[
k\ge\frac{\log n-\log\log n}{4\log(\frac{1}{\eps})}
\ge\frac{\log n}{8\log(\frac{1}{\eps})}.
\]
It follows that
\[
r\ge c\frac{\log n}
{\eps^2\log(1/\varepsilon)},
\]
where $c=c_1/8>0$ depends only on $C$.

\end{proof}

\section{Applications of Theorem \ref{thm: main}}
\subsection{Approximating convex bodies with polytopes}
A \textsl{convex body} $K \subset \R^n$ is a convex, compact set with non-empty interior. We say that $K$ is symmetric (with respect to $0$) if $K=-K$. A \textsl{polytope} $P \subset \R^n$ is a convex body given by \\$P = \conv(V)$ where $|V| < \infty$.
In \cite{Barvinok2014} the following is proven.
\begin{thm}\label{thm:barvinok} Let $K \subset \R^n$ be a symmetric convex body and let $\frac{1}{\sqrt{n}} < \eps < \frac{1}{2}$. There exists a polytope $P=\conv(V)$ with $|V| \leq e^{cn\eps^2\log(\frac{1}{\eps})}$ such that $\eps K \subset P \subset K$. Here $c>0$ is some universal constant.
\end{thm}
Using Theorem \ref{thm: main}, we provide a new proof of Theorem \ref{thm:barvinok} for $\eps > \sqrt{\frac{\log n}{n}}$. We give the necessary background for this result now. First, a density argument allows us to assume that $K$ is smooth, in the sense that each $x \in \partial K$ admits a unique outer unit normal $\nu_x$. Denoting by $K^{\circ} = \{x \in \R^n: \max\limits_{y \in K} \langle x,y \rangle \leq 1 \}$ the dual body of $K$, for any $x \in \partial K$ there exists a unique $x^* \in \partial K^{\circ}$ such that $\langle x, x^*\rangle = 1$, and we have $x^* = \frac{\nu_x}{\langle x, \nu_x \rangle}$. It is easy to verify that a polytope $P = \conv(V) \subset K$ satisfies $\eps K \subset P$ if and only if $V \cap S(x,\eps) \neq \emptyset$ for all $x \in \partial K$, where 
\[ S(x,\eps) = \{y \in K: \langle y, x^* \rangle \geq \eps \}. \]
We call a set $V =(v_i)_{i=1}^N \subset \partial K $ a \textsl{maximal $\eps$-orthogonal} subset of $K$ if $V$ is maximal with respect to the condition $|\langle v_i, v_{j}^* \rangle| \leq \eps$ for all $i < j$. Note that if $V$ is a maximal $\eps$-orthogonal subset of $K$, then $\eps K \subset P = \conv(\pm v_i)_{i=1}^N \subset K$ (where we have used $-v_i \in K$ by symmetry). 

\begin{proof}[Proof of Theorem \ref{thm:barvinok}]
    Let $\sqrt{\frac{\log n}{n}} < \eps < \frac{1}{2}$, and let $ (v_i)_{i=1}^N \subset \partial K$ be any maximal $\eps$-orthogonal subset of $K$. Let $P = \conv(\pm v_i)_{i=1}^N$. As explained above, we have $\eps K \subset P \subset K$. Let $a_{ij} = \langle v_i,v_j^* \rangle$ and let $A = (a_{ij})_{i,j=1}^N$. Then $A$ satisfies $a_{ii}=1$ for all $i$, $|a_{ij}| \leq \eps$ for all $i<j$, and $|a_{ij}|\leq 1$ for all $i>j$. By Theorem \ref{thm: main} we have $\rank(A) \geq c\frac{\log N}{\eps^2 \log(\frac{1}{\eps})}$. We also have $\rank(A) \leq n$, finishing the proof.
\end{proof}

\subsection{Cross-intersecting pairs}
In \cite{Alon2009}, the following implication of Theorem \ref{thm:alon} is proved.
\begin{prop}\label{prop:cross-intersecting original alon}
    Let $c, \alpha$ be positive constants satisfying $c\alpha > 1$.
Let $(X_i,Y_i)_{1\leq i\leq n}$ be a collection of $n$ pairs of 
subsets of a $k$-element set. Suppose that $X_i \cap Y_i = \emptyset$
for all $i \in [n] = \{1,2,\ldots,n\}$ and that for all distinct 
$i,j \in [n]$,
\[
    \left| |X_i \cap Y_j| - c(k+1) \right|
    < \frac{\sqrt{k+1}}{\alpha}.
\]
Then the number of pairs, $n$, satisfies
\[
    n < \frac{c^2\alpha^2}{c^2\alpha^2-1}(k+1).
\]
In particular, $n = O_{c,\alpha}(k)$.
\end{prop}
Our Theorem \ref{thm: main} provides an analogues result for the variant where $|X_i \cap Y_j|$ is controlled only for all $i<j$.
\begin{prop}\label{prop:cross-intersecting new}
Let $c,\alpha>0$ satisfy $c\alpha>1$. Let $(X_i,Y_i)_{i=1}^n$
be pairs of subsets of a $k$-element set such that
\[
X_i\cap Y_i=\varnothing\qquad(1\le i\le n)
\]
and
\[
\bigl||X_i\cap Y_j|-c(k+1)\bigr|
<\frac{\sqrt{k+1}}{\alpha}
\qquad(i<j).
\]
Then
\[
n\le
\frac{(k+1)\log\!\left(
\alpha^2(k+1)\max\{c^2,(1-c)^2\}
\right)}
{\log(c^2\alpha^2)-1+\dfrac{1}{c^2\alpha^2}}.
\]
In particular, $n=O_{c,\alpha}\!\bigl(k\log(k+1)\bigr)$.
\end{prop}

\begin{proof}
Let $X$ be the $n\times k$ matrix whose rows are the incidence vectors
of the sets $X_i$, and let $Y$ be the $k\times n$ matrix whose columns
are the incidence vectors of the sets $Y_j$. Define
\[
A=J-\frac{1}{c(k+1)}XY,
\]
where $J$ is the all-ones matrix. Thus
\[
a_{ij}=1-\frac{|X_i\cap Y_j|}{c(k+1)},
\qquad
\operatorname{rank}A\le k+1.
\]
The hypotheses imply
\[
a_{ii}=1,
\qquad
|a_{ij}|\le\varepsilon:=\frac{1}{c\alpha\sqrt{k+1}}
\quad(i<j).
\]
For $i>j$, the bound $0\le |X_i\cap Y_j|\le k$ gives
\[
|a_{ij}|\le C:=\max\!\left\{1,\frac{1}{c}-1\right\}.
\]
Applying Theorem \ref{thm: main} in the form of (\ref{eq:r general bound with s}) and using $\operatorname{rank}A\le k+1$, we obtain
\[
n\left(\log(1+s)-\frac{s}{c^2\alpha^2}\right)
\le
2(k+1)\log\!\left(Cc\alpha\sqrt{k+1}\right).
\]
Choose $s=c^2\alpha^2-1>0$. This yields
\[
n\left(\log(c^2\alpha^2)-1+\frac{1}{c^2\alpha^2}\right)
\le
(k+1)\log\!\left(C^2c^2\alpha^2(k+1)\right).
\]
The coefficient on the left is positive because $c\alpha>1$. Finally,
$
C^2c^2=\max\{c^2,(1-c)^2\},
$
which finishes the proof.
\end{proof}

\section{Tightness of Theorem \ref{thm: main}}
In this section we prove that Theorem \ref{thm: main} is tight, up to a constant, in the range $0 < \eps \leq \sqrt{\frac{\log n}{n}}$.
\begin{prop}\label{prop:sharpness-critical-scale}
For every sufficiently large integer $n$, there exists a real
$n\times n$ matrix $A=(a_{ij})_{i,j=1}^n$ satisfying
\[
    a_{ii}=1,\qquad
    |a_{ij}|\le\frac1{\sqrt n}\quad(i<j),\qquad
    |a_{ij}|\le1\quad(i>j),
\]
such that
\[
    \operatorname{rank}A
    \le (1+o(1))\frac{n\log\log n}{\log n},
\]
where $o(1)\to0$ as $n\to\infty$.
\\
Moreover, for any sufficiently large $n$ and $0 < \eps \leq \sqrt{\frac{\log n}{n}}$, there exists a real $n \: \times \: n$ matrix $A = (a_{ij})_{i,j=1}^n$ satisfying 
\[
    a_{ii}=1,\qquad
    |a_{ij}|\le\eps\quad (i<j),\qquad
    |a_{ij}|\le1\quad(i>j),
\]
such that
\[ \operatorname{rank} A \leq c\frac{n}{\log(\frac{1}{\eps})}\log \left(1+ \frac{\log(\frac{1}{\eps})}{n\eps^2}\right) ,\]
where $c>0$ is an absolute constant.
\end{prop}

\begin{proof}
We start with the case $\eps = \frac{1}{\sqrt{n}}$ for simplicity.
We first describe the construction for a special choice of infinitely many $n$'s, and then adapt it to
every sufficiently large $n$.
Let $d$ be a power of four and let $2\le k\le\sqrt d$. By
Lemma~\ref{lem:sharpness-bases} below, there exist $k$ orthonormal bases of
$\mathbb R^d$ such that
\begin{equation}\label{eq:sharpness-cross-products}
    |\langle u,v\rangle|=\frac1{\sqrt d}
\end{equation}
whenever $u$ and $v$ belong to different bases.

Arrange all $kd$ basis vectors in a single list, keeping the vectors from
each basis together, and let $G$ be their Gram matrix. Then
$\operatorname{rank}G=d$. Viewed as a $k\times k$ matrix of blocks of
size $d\times d$, its diagonal blocks are $I_d$, while every entry in an
off-diagonal block has magnitude $d^{-1/2}$.

\noindent Fix $\rho>1$, and set
\[
    D=\operatorname{diag}
    \bigl(I_d,\rho I_d,\rho^2I_d,\ldots,\rho^{k-1}I_d\bigr),
    \qquad A=DGD^{-1}.
\]
Let $n = kd$. Since $D$ is invertible, $A$ is an $n \times n$ matrix with $\operatorname{rank}A=d$. If the blocks are
indexed by $s,t\in\{0,\ldots,k-1\}$, then
\[
    A_{st}=\rho^{s-t}G_{st}.
\]
Thus the diagonal blocks remain $I_d$. Above the block diagonal, the
entries shrink by a factor of at least $\rho$; below it, the largest
possible enlargement is $\rho^{k-1}$. Consequently,
\begin{equation}\label{eq:sharpness-rescaled-bounds}
\begin{aligned}
    a_{ii}&=1,\\
    |a_{ij}|&\le\frac1{\rho\sqrt d}\qquad(i<j),\\
    |a_{ij}|&\le\frac{\rho^{k-1}}{\sqrt d}\qquad(i>j).
\end{aligned}
\end{equation}
Choosing $\rho=\sqrt k$, the upper-triangular bound in~\eqref{eq:sharpness-rescaled-bounds} becomes $\frac1{\rho\sqrt d}=\frac1{\sqrt n},$
while the lower-triangular bound becomes $\frac{\rho^{k-1}}{\sqrt d}
=\sqrt{\frac{k^{k-1}}d}.$
Requiring $d = \frac{n}{k} \geq k^{k-1}$ gives $|a_{ij}|\leq 1$ for all $i>j$; Taking $d$ to be the smallest power of four satisfying $d \geq k^{k-1}$ we get the requirements 
$k^{k-1}\le d<4k^{k-1}$, i.e
\[
    k^k\le n<4k^k,\qquad \operatorname{rank}A=\frac nk.
\]
Hence $\log n=k\log k+O(1)$, and therefore
\[
    \operatorname{rank}A
    =(1+o(1))\frac{n\log\log n}{\log n}.
\]
This proves the asserted bound along an infinite sequence of matrix sizes.

Now let $n$ be arbitrary and sufficiently large. Choose $d$ to be the
largest power of four not exceeding $n/\log n$, and set
\begin{equation}\label{eq:sharpness-all-sizes-parameters}
    \rho=\sqrt{\frac nd},\qquad
    k=1+\left\lfloor\frac{\log d}{\log(n/d)}\right\rfloor.
\end{equation}
For sufficiently large $n$, we have $2\le k\le\sqrt d$. Moreover,
\[
    \frac1{\rho\sqrt d}=\frac1{\sqrt n},
    \qquad \rho^{k-1}\le\sqrt d.
\]
Thus~\eqref{eq:sharpness-rescaled-bounds} gives a matrix $B$ of size
$M=kd$ and rank $d$, whose upper-triangular entries have magnitude at most
$n^{-1/2}$ and whose lower-triangular entries have magnitude at most $1$.
Notice that the perturbation is chosen using the final size $n$, even
though $B$ itself has size $M$.

Write $n=hM+t$, where $0\le t<M$, and let $B_t$ be the leading
$t\times t$ principal submatrix of $B$. Form the block-diagonal matrix
\[
    A=\underbrace{B\oplus\cdots\oplus B}_{h\text{ copies}}\oplus B_t,
\]
omitting $B_t$ when $t=0$. All entries between these blocks are zero,
so $A$ satisfies the required entry bounds. Since
$\operatorname{rank}B_t\le d$, we also have
\begin{equation}\label{eq:sharpness-final-rank}
    \operatorname{rank}A\le hd+d\le\frac nk+d.
\end{equation}
Finally, the choice of $d$ gives
\[
    \frac{n}{4\log n}<d\le\frac{n}{\log n},
\]
and hence
\[
    \log(n/d)=\log\log n+O(1),\qquad
    \log d=\log n-\log\log n+O(1).
\]
It follows from~\eqref{eq:sharpness-all-sizes-parameters} that
\[
    k=(1+o(1))\frac{\log n}{\log\log n},
    \qquad d=o\!\left(\frac nk\right).
\]
Substituting these estimates into~\eqref{eq:sharpness-final-rank} proves
the proposition for $\eps = \frac{1}{\sqrt{n}}$.
For general $\eps$ satisfying $0 <\eps\le\sqrt{\frac{\log n}{n}}$, choose $d$ to be the largest power of four not exceeding
$n/(4\log n)$, and put
\[
\rho=\frac1{\eps\sqrt d},
\qquad
k=1+\left\lfloor
\frac{\log d}{\log(1/(\eps^2d))}
\right\rfloor.
\]
Then
\[
\frac{n}{16\log n}<d\le\frac{n}{4\log n},
\qquad
\varepsilon^2d\le\frac14.
\]
Thus $\rho\ge2$, and, for sufficiently large $n$,
\[
1\le k\le1+\frac{\log d}{\log4}\le\log n\le\sqrt d.
\]
The construction therefore applies (when $k=1$, simply
take $B=I_d$), with
\[
\frac1{\rho\sqrt d}=\eps,
\qquad
\rho^{k-1}\le\sqrt d.
\]
The same block-diagonal construction as above gives an $n\times n$
matrix $A$ with the required entry bounds and
\[
\operatorname{rank}A
\le \frac nk+d
\leq
c\frac{n}{\log(\frac{1}{\eps})}
\log\left(1+\frac{\log(\frac{1}{\eps})}{n\eps^2}\right).
\]
Here $c>0$ is an absolute constant. Indeed, $d\le n/k$ and
\[
k=\left\lfloor
\frac{2\log(1/\eps)}{\log(1/(\eps^2d))}
\right\rfloor
\ge\frac{\log(1/\eps)}{\log(1/(\eps^2d))}.
\]
Moreover, since $d>n/(16\log n)$ and
$\log n\le4\log(1/\eps)$, we have
\[
\log\left(\frac1{\eps^2d}\right)
\le\log\left(1+\frac{64\log(1/\eps)}{n\eps^2}\right)
\le64\log\left(1+\frac{\log(1/\eps)}{n\eps^2}\right),
\]
which proves the last inequality.
\end{proof}

\textbf{Remark.} For $\eps > \sqrt{\frac{\log n}{n}}$, our bound coincides with Alon's bound for the perturbed identity case (Theorem \ref{thm:alon}). This bound is known to be tight up to the $\log(\frac{1}{\eps})$ factor; see the discussion in \cite{Alon2009}. One possible way of demonstrating this is by taking the Gram matrix of appropriately many random unit vectors. We do not have a better construction for the perturbed triangular case; the construction demonstrating tightness of Theorem \ref{thm:alon}
up to the $\log(\frac{1}{\eps})$ factor is the best the author is aware of for the perturbed triangular case as well.

For completeness, we conclude with an elementary construction of the orthonormal bases used
in the proof of Proposition \ref{prop:sharpness-critical-scale}. Such bases are called \emph{mutually unbiased}.

\begin{lem}\label{lem:sharpness-bases}
Let $q=2^m$, where $m\ge1$, and set $d=q^2$. There exist $q$ orthonormal
bases of $\mathbb R^d$ such that the inner product of any two vectors
from different bases has magnitude $d^{-1/2}$.
\end{lem}

\begin{proof}
We identify points of $\mathbb F_q^2$ with the coordinates of $\R^d$ in the obvious way: Regard vectors in \(\mathbb R^{q^2}\) as \(q\times q\) arrays of real numbers
\[
z=(z_{x,y})_{x,y\in\mathbb F_q},
\]
whose rows and columns are indexed by \(\mathbb F_q\). For each slope $a\in\mathbb F_q$, we define the $q$ lines
\[
    \ell_{a,b}=\{(x,ax+b):x\in\mathbb F_q\},
    \qquad b\in\mathbb F_q,
\]
so each line corresponds to a choice of $q$ coordinates of the $d=q^2$ coordinates of $\R^d$, each family of lines with the same slope partition the $q^2$ coordinates into $q$ coordinate-subsets of size $q$, and two coordinate-sets that belong to lines with different slopes intersect at exactly one coordinate.

On each line, we place the so called Hadamard basis of $q$ vectors whose coordinates
on that line are all $\pm q^{-1/2}$, and extend the vectors by zero
outside the line. This basis is given by the columns of the so called Hadamard matrix, which in turn is given by the following Kronecker product
\[
    H_q=
    \left(
    \frac1{\sqrt2}
    \begin{pmatrix}
        1&1\\
        1&-1
    \end{pmatrix}
    \right)^{\otimes m},
\]
after identifying its $q$ coordinates with the points of the line.

For a fixed slope, this gives $q^2=d$ orthonormal vectors: vectors
supported on the same line are orthonormal by construction, while vectors
supported on different parallel lines have disjoint supports.

Since for two different slopes, any two supporting lines intersect at exactly
one point, the inner product of the corresponding vectors therefore
consists of a single nonzero term, whose magnitude is $q^{-1/2}q^{-1/2}=\frac1q=\frac1{\sqrt d}.$
The $q$ slopes thus give the required $q$ orthonormal bases.
\end{proof}

\section{Appendix: on invertibility}
Let $A = (a_{ij})_{i,j=1}^n$ be a real $n$ by $n$ matrix such that $a_{ii} = 1$ for all $i$ and $|a_{ij}| \leq \eps$ for all $i \neq j$. If $\eps \leq \frac{1}{n}$, $A$ is diagonally dominant matrix, and so it is invertible. How small does $\eps$ have to be for a perturbed triangular matrix to be invertible?

Theorem \ref{thm: main} promises that the rank of an $n$ by $n$ perturbed triangular matrix is linear in $n$ whenever $\eps \leq \frac{1}{n^{\frac{1}{2} + \delta}}$ for any fixed $\delta >0$. Surprisingly, to get full rank, $\eps$ has to be exponentially small in $n$.

\begin{prop}\label{prop:invertibility}
    
Let $n\ge2$, and let $\eps_n$ be the unique positive solution of
\[
\sum_{j=1}^{n-1}\eps_n^{j/n}=1.
\]
Then every real $n\times n$ matrix $A=(a_{ij})_{i,j=1}^n$
satisfying
\[
|a_{ii}|\ge1,\qquad
|a_{ij}|\le\eps\quad(i<j),\qquad
|a_{ij}|\le1\quad(i>j)
\]
is invertible whenever $\eps<\eps_n$. Moreover, this threshold
is sharp, and
\[
\eps_n=(1+o(1))2^{-n}.
\]
\end{prop}

\begin{proof}
Put $t=\eps^{1/n}$ and let
\[
D=\operatorname{diag}(1,t,\ldots,t^{n-1}),
\qquad B=DAD^{-1}.
\]
Since $b_{ij}=t^{i-j}a_{ij}$, for every $i$ we have
\[
\sum_{j\neq i}|b_{ij}|
\le\sum_{j=1}^{i-1}t^{i-j}
+\sum_{j=i+1}^n t^{n+i-j}
=\sum_{j=1}^{n-1}t^j
=\sum_{j=1}^{n-1}\eps^{j/n}.
\]
If $\eps<\eps_n$, the last expression is strictly smaller
than $1$. Thus $B$ is strictly diagonally dominant and hence
invertible, and so is $A$.

To see that the threshold is sharp, take
\[
a_{ij}=
\begin{cases}
1,&i=j,\\
-\eps_n,&i<j,\\
-1,&i>j.
\end{cases}
\]
Applying the same conjugation with $t=\eps_n^{1/n}$,
every row of $B$ sums to
$1-\sum_{j=1}^{n-1}\eps_n^{j/n}=0$,
so $A$ is singular.

Finally, summing the geometric series gives
\[
2\eps_n^{1/n}=1+\eps_n.
\]
Since $\eps_n^{1/n}+\eps_n^{2/n}\le1$ for $n\ge3$, we have
$\eps_n^{1/n}\le(\sqrt5-1)/2$, and hence $n\eps_n=o(1)$.
Consequently,
\[
\eps_n=\left(\frac{1+\eps_n}{2}\right)^n
=(1+o(1))2^{-n},
\]
as required.
\end{proof}

\noindent\textbf{Acknowledgements.}\par
\noindent This research was funded by the European Union
(ERC, EACTP, 101142020).
Views and opinions expressed are however those of the author(s)
only and do not necessarily reflect those of the European Union
or the European Research Council Executive Agency.
Neither the European Union nor the granting authority can be
held responsible for them.

\end{document}